\documentclass[12pt]{article}
\usepackage[margin=1in]{geometry}
\usepackage{researchpreamble}  
\usepackage{booktabs,tabularx,array}
\DeclareMathOperator{\conv}{conv}

\definecolor{linkblue}{HTML}{022851}
\hypersetup{
	colorlinks=true,
	linkcolor=black,
	citecolor=linkblue,
	urlcolor=linkblue
}

\begin{document}

	\title{The Height Function Bisection Theorem for Convex Tetrahedra}
	\author{Connor Castillo \\
		University of California, Davis}
	\date{\today}
	\maketitle
	
	\begin{abstract}
		A polyhedron $P \subset \mathbb{R}^3$ is a height function if there exists a face $F$ of $P$ such that the orthogonal projection of $P$ onto the affine plane containing $F$ lies entirely in $F$. We prove that if the obtuse-edge subgraph of a tetrahedron $T$ is isomorphic to $2K_2$ or $P_4$, then every planar bisection of $T$ into two height-function polyhedra induces a tetrahedral subdivision.
	\end{abstract}
	
	
	\section{Introduction}
	\indent Previously, in \cite{HFCJ}, we discussed the notion of height function polyhedra and utilized classifications based on dihedral angles to determine which types of tetrahedra were themselves height functions. We then demonstrated that, if a tetrahedron was not already a height function, then at most one planar bisection was needed to produce two tetrahedra that are height functions. After proving these primary results, we conjectured the following.
	
	\medskip
	
	\textit{"Let $T \subset \bbR^3$ be a convex nondegenerate tetrahedron of Class~2(b) or Class~3(b). If $\Pi$ is an affine plane that induces a planar bisection $T = P_0 \cup P_1$, where $P_0$ and $P_1$ are height functions, then $P_0$ and $P_1$ must be tetrahedra."}
	
	\medskip

	\noindent Within this paper, we provide a proof of this conjecture by classifying proper planar bisections and demonstrating that all such bisections fail to induce a height function decomposition.
	
	In Section \ref{Prelims}, we review the formal mathematical description of height functions and the associated dihedral angle criterion previously used to analyze tetrahedra with respect to their dihedral angle configurations. We then expand upon our previous criterion to include all convex polyhedra, allowing us to determine whether an arbitrary convex polyhedron admits a foundation. 
	
	In Section \ref{sec3}, we focus on graph-theoretic representations of tetrahedra and their dihedral configurations. We do so by considering edge colorings of the $1$-skeleton of an arbitrary tetrahedron identified by the graph $K_4$, a method well established in prior literature. We then use these graph-theoretic representations to define Class 2(b) and Class 3(b) in greater resolution, as well as produce a description of their \textit{color-preserving} automorphism groups.
	
	In Section \ref{sec4}, we discuss affine planes that induce proper bisections of a tetrahedron and their associated combinatorial definition. By doing so, we eliminate the need to consider more constrained geometric descriptions and give way to the subsequent analysis of combinatorial symmetries arising from bisections on colored graphs. We then use these classifications in Section \ref{sec5}, where we prove the conjecture.
	
	\section{Preliminaries}\label{Prelims}
	In earlier work \cite{HFCJ}, the problem of supporting overhanging features in 3D printing motivated the following definition and its dihedral angle characterization for tetrahedra.
	\begin{definition}\label{def:heightfunction}
		A polyhedron $P$ is called a \textit{height function} if there exists a face 
		$F \in F(P)$, where $F(P)$ denotes the set of two-dimensional faces of $P$, such that the orthogonal projection 
		$\pi_F \colon \mathbb{R}^3 \to \mathrm{aff}(F)$ satisfies
		\[
		\pi_F(P) \subseteq F.
		\]
		In this case, we call the face $F$ a \textit{foundation} of $P$.
	\end{definition}
	\begin{lemma}[Height-Criterion for Tetrahedra]\label{L1}
		Let $T  \subset \mathbb{R}^3$ be a tetrahedron and $F$ be a face of $T$ with edges $e_1,e_2,e_3$.
		Then $T$ is a height function relative to the foundation $F$ if and only if the dihedral angles along the edges of $F$ are all non-obtuse.
	\end{lemma}
	\noindent Because we later intend to analyze height function feasibility with respect to planar bisections that decompose a tetrahedron into at least one polyhedron of at most 6 vertices, we require a more generalized criterion. Conveniently, we find that Lemma~\ref{L1} indeed naturally admits an identical extension to all convex polyhedra.
	\begin{lemma}[Generalized Polyhedron-Height Criterion]\label{lemma:GPHC}
		Let $P \subset \bbR^3$ be an arbitrary convex polyhedron. $P$ is a height function if and only if $P$ has at least one face $F \in F(P)$ such that every dihedral angle along an edge of $F$ is non-obtuse.
	\end{lemma}
	
	\begin{proof}
		Let $P=\conv\set{v_1,\dots,v_n}\subset\bbR^3$ be a convex polyhedron. Suppose $P$ is a height function. Then there exists a face $F_1$ such that $\pi_{F_1}(P)\subseteq F_1$. Suppose, for the purpose of contradiction, that $F_1$ has an obtuse dihedral angle along some edge $[v_1,v_2]$. Let $F_2$ denote the adjacent face sharing this edge, and choose vertices $v_3\in F_2\setminus[v_1,v_2]$ and $v_4\in F_1\setminus[v_1,v_2]$. Define the unit vector along their common edge by
		\begin{equation*}
			\hat{h}=\frac{v_2-v_1}{\lVert v_2-v_1\rVert}
		\end{equation*}
		and the components of $v_3-v_1$ and $v_4-v_1$ orthogonal to $\hat{h}$ by
		\begin{equation*}
			u_1=(v_3-v_1)-\langle v_3-v_1,\hat{h}\rangle\hat{h},
			\qquad
			u_2=(v_4-v_1)-\langle v_4-v_1,\hat{h}\rangle\hat{h}.
		\end{equation*}
		The interior dihedral angle $\theta$ along $[v_1,v_2]$ satisfies
		\begin{equation*}
			\cos\theta=\frac{\langle u_1,u_2\rangle}{\lVert u_1\rVert\lVert u_2\rVert}.
		\end{equation*}
		Since $\theta>\pi/2$, we have $\langle u_1,u_2\rangle<0$. The orthogonal projection of $v_3$ onto the supporting plane of $F_1$ is
		\begin{equation*}
			\pi_{F_1}(v_3)
			=v_1+\langle v_3-v_1,\hat{h}\rangle\hat{h}
			+\frac{\langle u_1,u_2\rangle}{\lVert u_2\rVert^2}u_2.
		\end{equation*}
		Since
		\begin{equation*}
			\frac{\langle u_1,u_2\rangle}{\lVert u_2\rVert^2}<0,
		\end{equation*}
		the projected point lies on the opposite side of the line through $v_1,v_2$ from $F_1$. Consequently, $\pi_{F_1}(v_3)\notin F_1$. Since $v_3\in P$, this contradicts $\pi_{F_1}(P)\subseteq F_1$. Therefore every dihedral angle along an edge of $F_1$ is non-obtuse.
		
		Conversely, suppose there exists a face $F_1$ such that every dihedral angle along an edge of $F_1$ is non-obtuse. Let $n_1$ denote its outward unit normal. For each edge $e$ of $F_1$, let $F_e$ denote the adjacent face with outward unit normal $n_e$. Since $\theta_e\leq\pi/2$, we have
		\begin{equation*}
			\langle n_1,n_e\rangle=-\cos\theta_e\leq 0.
		\end{equation*}
		Fix an arbitrary $x\in P$ and an arbitrary $v\in e$. Since $n_1,n_e$ are outward normals, the supporting half-space inequalities give
		\begin{equation*}
			\langle x-v,n_1\rangle\leq 0,
			\qquad
			\langle x-v,n_e\rangle\leq 0.
		\end{equation*}
		The orthogonal projection of $x$ onto the supporting plane of $F_1$ is
		\begin{equation*}
			\pi_{F_1}(x)=x-\langle x-v,n_1\rangle n_1.
		\end{equation*}
		Taking the inner product with $n_e$ yields
		\begin{align*}
			\langle\pi_{F_1}(x)-v,n_e\rangle
			&=\langle x-v,n_e\rangle
			-\langle x-v,n_1\rangle\langle n_1,n_e\rangle\\
			&\leq 0.
		\end{align*}
		Hence $\pi_{F_1}(x)$ lies in the supporting half-plane of $F_1$ determined by $e$. Since $e$ was arbitrary and $F_1$ is the intersection of its supporting half-planes, it follows that
		\begin{equation*}
			\pi_{F_1}(x)\in F_1.
		\end{equation*}
		As $x\in P$ was arbitrary, we conclude that
		\begin{equation*}
			\pi_{F_1}(P)\subseteq F_1.
		\end{equation*}
		Therefore $P$ is a height function.
	\end{proof}
	
	\section{Edge Colorings of Tetrahedra}\label{sec3}
	\begin{figure}
		\begin{center}
			\includegraphics[scale=.8]{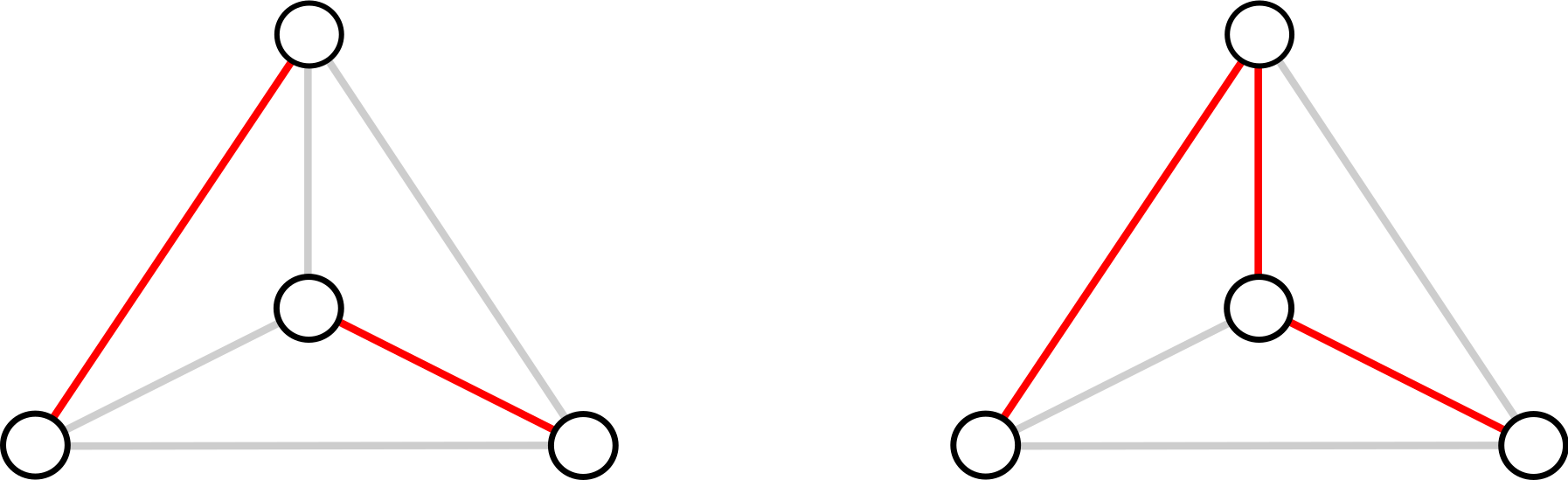}
		\end{center}
		\caption{(\textit{Left.}) $K_4$ graph overlaid with the $G_O(c) \cong 2K_2$  red subgraph. (\textit{Right.}) $K_4$ graph overlaid with the $G_O(c) \cong P_4$ red subgraph.}
	\end{figure}
	Let $ABCD$ be a nondegenerate convex tetrahedron. Since each pair of vertices of $ABCD$ determines an edge, its $1$-skeleton is isomorphic to the complete graph $K_4$. We fix the identification
	\begin{equation*}
		V(K_4)=  \set{A,B,C,D}
	\end{equation*}
	under which each edge $UV \in E(K_4)$ corresponds to the geometric edge $\overline{UV}$ of $ABCD$. Through this correspondence, we may represent the qualitative dihedral angle configurations of $ABCD$ by assigning labels to the edges of $K_4$. In particular, let
	\begin{equation*}
		\sL = \set{A,R,O}
	\end{equation*}
	denote the set of labels corresponding to acute, right, and obtuse dihedral angles, respectively, and define a coloring of $K_4$ by
	\begin{equation*}
		c: E(K_4) \to \sL.
	\end{equation*}
	Although every Euclidean tetrahedron determines an edge coloring of $K_4$ through its dihedral angles, the converse does not hold in general. Indeed, Fiedler's work~\cite{FMG,FQA} identifies geometric conditions that an edge coloring must satisfy to be \textit{realizable}. Accordingly, we restrict our attention to the set $\sR$ of geometrically realizable edge colorings of $K_4$. Additionally, for any coloring $c \in \sR$, we define the associated labeled edge sets and the corresponding spanning subgraphs on $K_4$ by
	\begin{equation*}
		E_i(c) = c^{-1}(\set{i}), \quad G_i(c) = (V(K_4),E_i(c)), \quad i \in \sL.
	\end{equation*}
	Because the colorings of $\sR$ are defined with respect to labeled graphs, we naturally anticipate the existence of symmetrical configurations under a permutation of vertices. In particular, we consider the left group action of $S_4$ on $\sR$ defined by
	\begin{equation*}
		(\sigma \cdot c)(UV) = c(\sigma^{-1}(U)\sigma^{-1}(V))
	\end{equation*}
	where $\sigma \in S_4$ and $UV \in E(K_4)$. 
	Under the action of $S_4$, the set $\sR$
	decomposes into 19 distinct orbits \cite{FQA}.
	Of these, precisely three correspond to
	tetrahedra that do not admit a foundation
	under Lemma~\ref{lemma:GPHC}. Although these constitute three distinct
	coloring equivalence classes, their obtuse
	spanning subgraphs exhibit only two
	isomorphism types. In particular, two
	classes satisfy
	\[
	G_O(c)\cong 2K_2,
	\]
	while the remaining class satisfies
	\[
	G_O(c)\cong P_4.
	\]
	In the terminology of \cite{HFCJ}, the two coloring classes with
	$G_O(c)\cong 2K_2$ comprise Class~2(b), while the class with
	$G_O(c)\cong P_4$ is Class~3(b). Throughout the remainder of the
	paper, we refer to these configurations by the isomorphism type of their obtuse spanning subgraph.
	
	To classify planar bisections up to symmetries of the obtuse edge configuration in the following section, we must first consider the automorphism group of the obtuse spanning graph. In particular, fix $c \in \sR$ such that $G_O(c) \cong 2K_2$
	or $G_O(c) \cong P_4$. Since $G_O(c)$ has the same vertex set as $K_4$, its automorphism group is
	\begin{equation*}
		\operatorname{Aut}(G_O(c))
		= \set{\sigma \in S_4 \mid \sigma(E_O(c)) = E_O(c)},
	\end{equation*}
	where $\sigma$ acts on edges by $UV \mapsto \sigma(U)\sigma(V)$.
	
	\begin{proposition}
		Let $c \in \sR$ satisfy $G_O(c) \cong 2K_2$ and let $c'\in \sR$ satisfy $G_O(c) \cong P_4$. Then
		\begin{equation*}
			\operatorname{Aut}(G_O(c)) \cong D_4, \quad \operatorname{Aut}(G_O(c')) \cong C_2.
		\end{equation*}
	\end{proposition}
	\begin{proof}
		Without loss of generality, let $c \in \sR$ have an obtuse edge set
		\begin{equation*}
			E_O(c) = \set{AD,BC}.
		\end{equation*}
		An automorphism may independently exchange the endpoints of either obtuse edge, or interchange the two obtuse edges. Consequently,
		\begin{equation*}
			\operatorname{Aut}(G_O(c)) = \langle(AD),(BC),(AB)(CD)\rangle \cong D_4.
		\end{equation*} 
		Now let $c' \in \sR$ have an obtuse edge set
		\begin{equation*}
			E_O(c') = \set{AD,BD,BC}.
		\end{equation*}
		Since this graph is a path on four vertices, its only automorphisms are the identity and the reversal of the path. Therefore,
		\begin{equation*}
			\operatorname{Aut}(G_O(c')) = \set{e,(AC)(BD)} \cong C_2.
		\end{equation*}
	\end{proof}
	\begin{remark}
		Relabeling the vertices conjugates the corresponding automorphism
		group in $S_4$. Throughout the remainder of the paper, we use
		the labeled representatives $E_O(c)=\set{AD,BC}$ and
		$E_O(c')=\set{AD,BD,BC}$ for the $2K_2$ and $P_4$ cases,
		respectively.
	\end{remark}
	\section{Combinatorial Bisections}\label{sec4}
\begin{figure}
		\begin{center}
			\includegraphics[scale=.92]{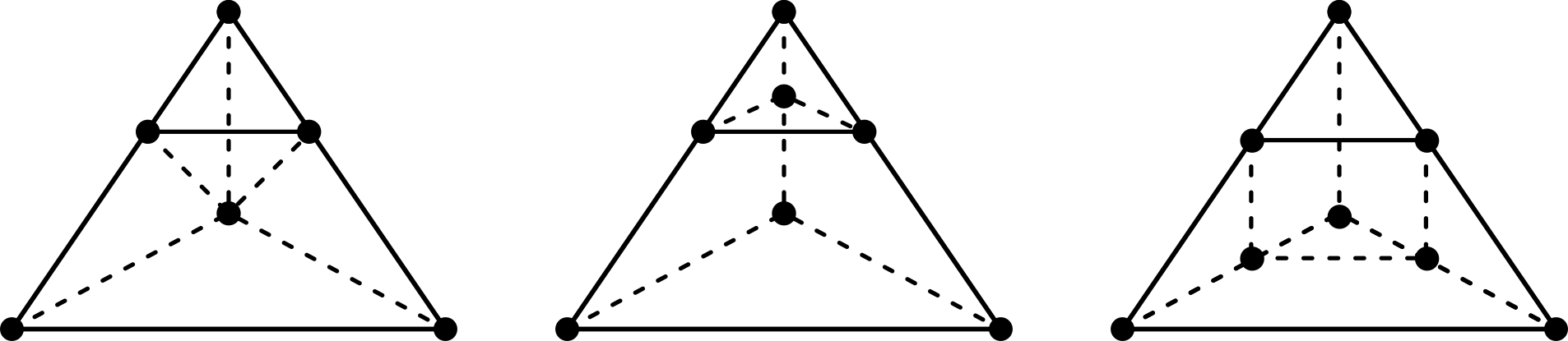}
		\end{center}
		\caption{(\textit{Left}) Bisection with pair $(\{\!\{1,2\}\!\},1)$. (\textit{Middle}) Bisection with pair $(\{\!\{1,3\}\!\},0)$. (\textit{Right}) Bisection with pair $(\{\!\{2,2\}\!\},0)$.}
		\label{fig:cuttings}
	\end{figure}

	Let $\Pi = \set{X \in \bbR^3 \mid L(X)=0}$ be an affine plane inducing a proper\footnote{A planar
		bisection is proper if both resulting polyhedra are
		three-dimensional.} planar bisection of a convex tetrahedron $ABCD$, where
	$L:\bbR^3\to\bbR$ is a nonconstant affine function. The affine function $L$ assigns a real value to each vertex. The sign of that value determines whether the vertex lies on the positive side of $\Pi$, on the negative side, or in $\Pi$. Accordingly, we introduce the following combinatorial representation.
	\begin{definition}[Combinatorial Bisection]
		Let $\Pi$ be an affine plane inducing a proper planar bisection of a tetrahedron $T$. Define the sign function 
		\begin{equation*}
			s_{\Pi}:V(K_4) \to \set{-1,0,1}, \quad s_{\Pi}(V) = \operatorname{sgn}(L(V)).
		\end{equation*}
		The \textit{combinatorial bisection} induced by $\Pi$ is the equivalence class
		\begin{equation*}
			\overline{s_{\Pi}}=\set{s_\Pi,-s_\Pi}.
		\end{equation*}
	\end{definition}
	\begin{remark}
		When given a fixed ordering of vertices $(A,B,C,D)$, we identify $s_{\Pi}$ as a sign vector
		\begin{equation*}
			(s_\Pi(A),s_{\Pi}(B),s_\Pi(C),s_\Pi(D)).
		\end{equation*}
	\end{remark}
	\noindent A combinatorial bisection $\overline{s_{\Pi}}$ records the position of each vertex relative to $\Pi$, allowing us to deduce how the plane $\Pi$ intersects the $1$-skeleton of a tetrahedron without specifying its exact geometric position. Consequently, we may classify the types of planar bisections by examining the cardinalities of the vertex partitions encoded by $\overline{s_{\Pi}}$. In particular, define
	\begin{equation*}
		k_+ = |s_\Pi^{-1}(\set{1})|, \quad k_- = |s_\Pi^{-1}(\set{-1})|, \quad k_0 = |s_\Pi^{-1}(\set{0})|.
	\end{equation*}
	Since a tetrahedron has four vertices, it follows that
	\begin{equation*}
		k_+ + k_- + k_0 = 4, \quad k_+,k_- \ge 1.
	\end{equation*}
	Reversing the orientation of \(\Pi\) interchanges \(k_+\) and \(k_-\) and leaves \(k_0\) unchanged. We therefore associate to each proper planar bisection the cardinality pair
	\begin{equation*}
		\bigl(\{\!\{k_+,k_-\}\!\},k_0\bigr)
	\end{equation*}
	where $\{\!\{k_+,k_-\}\!\}$ denotes the unordered multiset of vertex counts in the two open half-spaces. Since each open half-space contains at least one vertex and $k_++k_-+k_0=4$, there are four possible cardinality pairs. Table~\ref{tab:types} and Figure~\ref{fig:cuttings} describe these pairs and how $\Pi$ meets the $1$-skeleton of $ABCD$ in each case. Throughout, $P,Q,R,S$ denote points in the relative interiors of their respective edges.
	\begin{table}[h]
		\centering
		\begin{tabular}{c|l}
			\textbf{Pair} & \textbf{Geometric Description} \\
			\hline
			$(\{\!\{1,3\}\!\},0)$ & $\Pi$ meets the $1$-skeleton at $P,Q,R$\\
			$(\{\!\{2,2\}\!\},0)$ & $\Pi$ meets the $1$-skeleton at $P,Q,R,S$ \\
			$(\{\!\{1,2\}\!\},1)$ & $\Pi$ contains A vertex $V$ and meets two edges opposite to $V$ at $P$ and $Q$\\
			$(\{\!\{1,1\}\!\},2)$ & $\Pi$ contains the edge $\overline{UV}$ and meets its opposite edge at $P$
		\end{tabular}
		\caption{Classification of planar bisections by combinatorial type.}
		\label{tab:types}
	\end{table}
	
	As shown geometrically in \cite{HFCJ}, the cardinality pair $(\{\!\{1,1\}\!\},2)$ describes a tetrahedral subdivision. Since the proof of our primary results will be built on examining non-tetrahedral subdivisions, we restrict our attention to the remaining cardinality pairs and define the set of combinatorial bisections corresponding to proper planar bisections as
	\begin{equation*}
		\sB = \set{\overline{s_{\Pi}} \mid |s_{\Pi}^{-1}(\set{0})| < 2}.
	\end{equation*}
	Furthermore, to distinguish individual elements of $\sB$ within each cardinality pair, we use subscripts to record the positions of the vertices relative to $\Pi$.
	\begin{table}[H]
		\centering
		\begin{tabular}{c|l|c}
			\textbf{Cardinality Pair}
			& \textbf{Vertex Partition}
			& \textbf{Notation}\\
			\hline
			$(\{\!\{1,3\}\!\},0)$
			& Isolates vertex $V$
			& $\overline{s_V}$\\
			$(\{\!\{2,2\}\!\},0)$
			& Separates $UV$ from $WX$
			& $\overline{s_{UV\mid WX}}$\\
			$(\{\!\{1,2\}\!\},1)$
			& Contains $U$ and isolates $V$
			& $\overline{s_{U,V}}$
		\end{tabular}
		\caption{Notation for combinatorial bisections.}
		\label{tab:bisection-notation}
	\end{table}
	For each of the three cardinality pairs, the two resulting polyhedral components share the face $ABCD\cap\Pi$. This face is quadrilateral in the \((\{\!\{2,2\}\!\},0)\) case and triangular in the other two. Each edge of $ABCD \cap \Pi$ lies in a face of $ABCD$, so the interior dihedral angles of the two components along that edge are necessarily supplementary. Consequently, if one component has an acute dihedral angle along an edge of $ABCD \cap \Pi$, the other has an obtuse dihedral angle along the same edge. We formalize this concept as an obstruction to height function eligibility.
	\begin{proposition}\label{proposition:obstructions}
		Let $ABCD$ be a tetrahedron and let $\Pi$ induce a proper planar bisection with combinatorial bisection $\overline{s_{\Pi}}$. Then
		\begin{enumerate}
			\item If $\overline{s_{\Pi}}$ has cardinality pair $(\{\!\{1,3\}\!\},0)$ or $(\{\!\{1,2\}\!\},1)$, the common triangular face cannot be a foundation for the non-tetrahedral component.
			\item If $\overline{s_{\Pi}}$ has cardinality pair $(\{\!\{2,2\}\!\},0)$, the common quadrilateral face cannot be a foundation of either resulting polyhedron.
		\end{enumerate}
	\end{proposition}
	\begin{proof}
		Assume $ABCD$ is a tetrahedron and let $\Pi$ induce a proper planar bisection with combinatorial bisection $\overline{s_{\Pi}}$. First, suppose $\overline{s_{\Pi}}$ has cardinality pair $(\{\!\{1,3\}\!\},0)$ or $(\{\!\{1,2\}\!\},1)$. Then $ABCD$ decomposes into a tetrahedral component and a non-tetrahedral component that share a common face $ABCD \cap \Pi$. Let $\hat{n}_0$ denote the unit normal of the face $ABCD \cap \Pi$ pointing outward from the tetrahedral component, and let $\hat{n}_1,\dots \hat{n}_3$ denote the outward normals of the remaining faces of the tetrahedral component. Since the area-weighted sum of the outward normals satisfies\footnote{This expression is a standard result derived from the divergence theorem.}
		\begin{equation*}
			\sum^{3}_{i=0}A_i\hat{n}_i = 0, \quad A_i >0
			\label{areasum}
		\end{equation*}
		it follows that 
		\begin{equation*}
			\sum^{3}_{i=1}A_i\langle \hat{n}_0,\hat{n}_i \rangle = -A_0<0.
		\end{equation*}
		Thus at least one inner product $\langle \hat{n}_0,\hat{n}_i \rangle$ must be negative, implying that $ABCD \cap \Pi$ contains an acute dihedral angle in the tetrahedral component. Since the dihedral angles along the edges of $ABCD \cap \Pi$ are supplementary with respect to both components, it follows that $ABCD \cap \Pi$ contains an obtuse dihedral angle when considered in the non-tetrahedral component. Then by Lemma \ref{lemma:GPHC}, $ABCD \cap \Pi$ cannot be a foundation for the non-tetrahedral component.
		
		Now, suppose $\overline{s_{\Pi}}$ has cardinality pair $(\{\!\{2,2\}\!\},0)$. Then $ABCD$ decomposes into two non-tetrahedral components that share the face $ABCD \cap \Pi$. Let $\hat{n}_0, \dots , \hat{n}_3$ denote the outward unit normals of $ABCD$, with corresponding face areas $A_i >0$, and let $\hat{h}$ be a unit normal to $\Pi$. Taking the inner product of the area-normal sum with $\hat{h}$ yields
		\begin{equation*}
			\sum^{3}_{i=0}A_i\langle \hat{h},\hat{n}_i \rangle=0.
		\end{equation*}
		Since the outward normals of $ABCD$ necessarily span $\bbR^3$, these inner products cannot all vanish. Moreover, because $A_i>0$ for each $i$, they must contain both positive and negative values. In particular, there exist distinct $j,k \in \set{0,1,2,3}$ such that
		\begin{equation*}
			\langle \hat{h},\hat{n}_j \rangle>0, \quad \langle \hat{h}, \hat{n}_k \rangle<0.
		\end{equation*}
		Since the outward normals of the resulting non-tetrahedral components along $ABCD \cap \Pi$ are $\hat{h}$ and $-\hat{h}$, each resulting component has an obtuse dihedral angle along $ABCD \cap \Pi$. Therefore, by Lemma \ref{lemma:GPHC}, the quadrilateral face $ABCD \cap \Pi$ cannot be a foundation for either component. 
	\end{proof}
	\indent Fundamentally, the use of cardinality pairs to identify the combinatorial type of a bisection directly determines an equivalence relation on $\sB$ for an arbitrary uncolored tetrahedron. However, such an equivalence relation proves to be too coarse when discussing the unique types of bisections that occur with respect to fixed colorings. Indeed, for a fixed coloring $c \in \sR$ satisfying $G_O(c) \cong 2K_2$ or $G_O(c) \cong P_4$, two combinatorial bisections $\overline{s_{\Pi_1}}$ and $\overline{s_{\Pi_2}}$ may be cardinality equivalent while remaining combinatorially distinct with respect to the coloring. In particular, cardinality equivalence does not account for the arrangement of edge colors relative to the intersecting planes. For example, consider a coloring $c \in \sR$ satisfying
	\begin{equation*}
		E_O(c) = \set{AD,BD,BC}
	\end{equation*}
	and consider $\overline{s_{D}}$ and $\overline{s_{C}}$ defined by 
	\begin{equation*}
		\overline{s_{D}} = \overline{(-1,-1,-1,1)}, \quad \overline{s_{C}} = \overline{(-1,-1,1,-1)}.
	\end{equation*}
	Although $\overline{s_{D}}$ and $\overline{s_{C}}$ have cardinality $(\{\!\{1,3\}\!\},0)$, they differ in their interactions with the obtuse edges of $c$. In particular, the plane corresponding to $\overline{s_D} $ intersects two obtuse edges, whereas the plane corresponding to $\overline{s_C}$ intersects only one. Thus, these bisections are equivalent under the cardinality classification, but are not equivalent under any automorphism preserving the coloring $c$. Motivated by this dichotomy, we intend to distinguish the types of combinatorially distinct bisections that may occur with respect to fixed colorings satisfying $G_O(c) \cong 2K_2$ or $G_O(c) \cong P_4$, using cardinality equivalence as a starting point. 
	
	To begin, fix $c \in \sR$. The automorphism group $\operatorname{Aut}(G_O(c))$ acts on $\sB$ by relabeling the vertices:
	\begin{equation*}
		\sigma \cdot \overline{s_{\Pi}} = \overline{s_\Pi \circ \sigma^{-1}}, \quad \sigma \in \operatorname{Aut}(G_O(c)).
	\end{equation*}
	Two combinatorial bisections $\overline{s_{\Pi_1}}$ and $\overline{s_{\Pi_2}}$ are said to be equivalent under the action of $\operatorname{Aut}(G_O(c))$ if there exists $\sigma \in \operatorname{Aut}(G_O(c))$ such that 
	\begin{equation*}
		\sigma \cdot \overline{s_{\Pi_1}} = \overline{s_{\Pi_2}}.
	\end{equation*}
	Consequently, the equivalence classes are precisely
	the orbits of $\sB$ under the action of
	$\operatorname{Aut}(G_O(c))$. Thus, the set of
	combinatorially distinct bisections with respect
	to an arbitrary coloring is given by the quotient
	\begin{equation*}
		\sB/\operatorname{Aut}(G_O(c))
		=
		\set{
			\operatorname{Orb}_{\operatorname{Aut}(G_O(c))}
			(\overline{s_{\Pi}})
			\mid \overline{s_{\Pi}}\in\sB
		}.
	\end{equation*}
	Since the action of $\operatorname{Aut}(G_O(c))$ preserves the cardinality pairs, the orbits may be determined independently within each of the three non-tetrahedral cardinality types. By determining the orbits, we directly determine all of the combinatorially distinct bisections we must later consider.
	\begin{proposition}\label{prop:orbits}
		If $c \in \sR$ satisfies $G_O(c) \cong 2K_2$ and $c' \in \sR$ satisfies $G_O(c') \cong P_4$, then 
		\begin{equation*}
			|\sB/\operatorname{Aut}(G_O(c))| = 5, \quad |\sB/\operatorname{Aut}(G_O(c'))| = 11.
		\end{equation*}
	\end{proposition}
	\begin{proof}
		Fix $c,c'\in\sR$ and define the associated obtuse edge sets
		\begin{equation*}
			E_O(c)=\set{AD,BC}, \quad E_O(c') = \set{AD,BD,BC}
		\end{equation*}
		respectively. Recall that
		\begin{equation*}
			\operatorname{Aut}(G_O(c)) = \langle (AD),(BC),(AB)(CD) \rangle, \quad \operatorname{Aut}(G_O(c')) = \langle e,(AC)(BD) \rangle.
		\end{equation*}
		First, we consider bisections with cardinality $(\{\!\{1,3\}\!\},0)$. Observe that, because each bisection of this type is dependent upon the vertex it isolates, there are exactly four bisections:

		\begin{equation*}
			\overline{s_A}, \quad \overline{s_{B}}, \quad \overline{s_{C}}, \quad \overline{s_{D}}.
		\end{equation*}
		First, applying the elements of $\operatorname{Aut}(G_O(c))$ to $\overline{s_A}$ gives
		\begin{align*}
			(AD) \cdot \overline{s_{A}} &= \overline{s_{D}} \\
			(AB)(CD) \cdot \overline{s_{A}} &= \overline{s_{B}} \\
			(BC)(AB)(CD) \cdot \overline{s_{A}} &= \overline{s_C}.
		\end{align*}
		Thus, it follows that there is exactly one orbit with respect to $\operatorname{Aut}(G_O(c))$, namely 
		\begin{equation*}
			\operatorname{Orb}_{\operatorname{Aut}(G_O(c))}(\overline{s_A}) = \set{\overline{s_A},\overline{s_B},\overline{s_C},\overline{s_D}}.
		\end{equation*}
		Now, applying the element $(AC)(BD)$ of $\operatorname{Aut}(G_O(c'))$ to both $\overline{s_A}$ and $\overline{s_B}$ gives
		\begin{align*}
			(AC)(BD) &\cdot \overline{s_A} = \overline{s_C} \\
			(AC)(BD) &\cdot \overline{s_B} = \overline{s_D}.
		\end{align*}
		Thus, the orbits with respect to $\operatorname{Aut}(G_O(c'))$ are
		\begin{equation*}
			\operatorname{Orb}_{\operatorname{Aut}(G_O(c'))}(\overline{s_A}) = \set{\overline{s_A},\overline{s_C}}, \quad \operatorname{Orb}_{\operatorname{Aut}(G_O(c'))}(\overline{s_B})=  \set{\overline{s_B},\overline{s_D}}.
		\end{equation*}
		Hence, bisections of cardinality $(\{\!\{1,3\}\!\},0)$ contribute one orbit to $\sB / \operatorname{Aut}(G_O(c))$ and two orbits to $\sB/\operatorname{Aut}(G_O(c'))$.

		Now, we consider combinatorial bisections of cardinality $(\{\!\{2,2\}\!\},0)$. Each bisection of this type separates the vertices into two unordered pairs. Then there are three potential bisections:
		\begin{equation*}
			\overline{s_{AB\mid CD}}, \quad \overline{s_{AC\mid BD}}, \quad \overline{s_{AD\mid BC}}.
		\end{equation*}
		Observe that, after applying the elements of $\operatorname{Aut}(G_O(c))$ to $\overline{s_{AB \mid CD}}$ we obtain
		\begin{align*}
			e\cdot\overline{s_{AB\mid CD}}
			&=\overline{s_{AB\mid CD}}\\
			(AD)\cdot\overline{s_{AB\mid CD}}
			&=\overline{s_{AC\mid BD}}\\
			(AB)(CD)\cdot\overline{s_{AB\mid CD}}
			&=\overline{s_{AB\mid CD}}.
		\end{align*}
		Observe that, since the elements of $\operatorname{Aut}(G_O(c))$ preserve pairwise relationships of vertices, the remaining orbit of the bisection $\overline{s_{AD \mid BC}}$ is a singleton. Thus, it follows that the two distinct orbits with respect to $\operatorname{Aut}(G_O(c))$ are
		\begin{equation*}
			\operatorname{Orb}_{\operatorname{Aut}(G_O(c))}(\overline{s_{AB\mid CD}})
			=
			\{\overline{s_{AB\mid CD}}, 
			\overline{s_{AC\mid BD}}\}, \quad
			\operatorname{Orb}_{\operatorname{Aut}(G_O(c))}(\overline{s_{AD\mid BC}})
			=
			\{\overline{s_{AD\mid BC}}\}.
		\end{equation*}
		Now, for $\operatorname{Aut}(G_O(c'))$, observe that the only non-identity element $(AC)(BD)$ results in 
		\begin{align*}
			(AC)(BD) \cdot \overline{s_{AB\mid CD}} = \overline{s_{AB\mid CD}} \\
			(AC)(BD) \cdot \overline{s_{AC\mid BD}} = \overline{s_{AC\mid BD}} \\
			(AC)(BD) \cdot \overline{s_{AD \mid BC}} = \overline{s_{AD \mid BC}}.
		\end{align*}
		Hence, each orbit is a singleton, exhausting all potential bisections. More explicitly, the three distinct orbits with respect to $\operatorname{Aut}(G_O(c'))$ are
		\begin{align*}
			\operatorname{Orb}_{\operatorname{Aut}(G_O(c'))}(\overline{s_{AB\mid CD}}) &= \set{\overline{s_{AB\mid CD}}}, \\ \operatorname{Orb}_{\operatorname{Aut}(G_O(c'))}(\overline{s_{AC\mid BD}}) &= \set{\overline{s_{AC\mid BD}}}, \\ \operatorname{Orb}_{\operatorname{Aut}(G_O(c'))}(\overline{s_{AD \mid BC}}) &= \set{\overline{s_{AD\mid BC}}}.
		\end{align*}
		Therefore, the bisections of cardinality $(\{\!\{2,2\}\!\},0)$ contribute two orbits to $\sB/\operatorname{Aut}(G_O(c))$, and three orbits to $\sB / \operatorname{Aut}(G_O(c'))$.
		
		Finally, we consider combinatorial bisections of cardinality $(\{\!\{1,2\}\!\},1)$. Every bisection of this type contains exactly one vertex of $ABCD$ and isolates another. Thus, there are $2 \cdot \binom{4}{2} = 12$ potential bisections. In particular, they are
		\begin{equation*}
			\overline{s_{A,B}}, \quad \overline{s_{B,A}}, \quad \overline{s_{A,C}}, \quad \overline{s_{C,A}}, \quad \overline{s_{A,D}}, \quad \overline{s_{D,A}}, \quad \overline{s_{B,C}}, \quad \overline{s_{C,B}}, \quad \overline{s_{B,D}}, \quad \overline{s_{D,B}}, \quad \overline{s_{C,D}}, \quad \overline{s_{D,C}}.
		\end{equation*}
		First, applying the elements of $\operatorname{Aut}(G_O(c))$ to
		$\overline{s_{A,D}}$ gives
		\begin{align*}
			(AD)\cdot\overline{s_{A,D}}
			&=\overline{s_{D,A}}\\
			(AB)(CD)\cdot\overline{s_{A,D}}
			&=\overline{s_{B,C}}\\
			(BC)(AB)(CD)\cdot\overline{s_{A,D}}
			&=\overline{s_{C,B}}.
		\end{align*}
		Thus, the orbit of $\overline{s_{A,D}}$ is
		\begin{equation*}
			\operatorname{Orb}_{\operatorname{Aut}(G_O(c))}(\overline{s_{A,D}})
			=
			\set{
				\overline{s_{A,D}},
				\overline{s_{D,A}},
				\overline{s_{B,C}},
				\overline{s_{C,B}}
			}.
		\end{equation*}
		Now, applying the elements of $\operatorname{Aut}(G_O(c))$ to
		$\overline{s_{A,B}}$ gives
		\begin{align*}
			(AD)\cdot\overline{s_{A,B}}
			&=\overline{s_{D,B}}\\
			(BC)\cdot\overline{s_{A,B}}
			&=\overline{s_{A,C}}\\
			(AD)(BC)\cdot\overline{s_{A,B}}
			&=\overline{s_{D,C}}\\
			(AB)(CD)\cdot\overline{s_{A,B}}
			&=\overline{s_{B,A}}\\
			(AD)(AB)(CD)\cdot\overline{s_{A,B}}
			&=\overline{s_{B,D}}\\
			(BC)(AB)(CD)\cdot\overline{s_{A,B}}
			&=\overline{s_{C,A}}\\
			(AD)(BC)(AB)(CD)\cdot\overline{s_{A,B}}
			&=\overline{s_{C,D}}.
		\end{align*}
		Hence, the remaining orbit is
		\begin{equation*}
			\operatorname{Orb}_{\operatorname{Aut}(G_O(c))}(\overline{s_{A,B}})
			=\{
			\overline{s_{A,B}},
			\overline{s_{D,B}},
			\overline{s_{A,C}},
			\overline{s_{D,C}},
			\overline{s_{B,A}},
			\overline{s_{B,D}},
			\overline{s_{C,A}},
			\overline{s_{C,D}}
			\}.
		\end{equation*}
		Since these two orbits are disjoint and exhaust all
		twelve potential bisections, there are exactly two
		distinct orbits with respect to $\operatorname{Aut}(G_O(c))$.
		
		Now, for $\operatorname{Aut}(G_O(c'))$, applying its only non-identity
		element $(AC)(BD)$ gives
		\begin{align*}
			(AC)(BD)\cdot\overline{s_{A,B}}
			&=\overline{s_{C,D}}\\
			(AC)(BD)\cdot\overline{s_{B,A}}
			&=\overline{s_{D,C}}\\
			(AC)(BD)\cdot\overline{s_{A,C}}
			&=\overline{s_{C,A}}\\
			(AC)(BD)\cdot\overline{s_{A,D}}
			&=\overline{s_{C,B}}\\
			(AC)(BD)\cdot\overline{s_{D,A}}
			&=\overline{s_{B,C}}\\
			(AC)(BD)\cdot\overline{s_{B,D}}
			&=\overline{s_{D,B}}.
		\end{align*}
		Since $(AC)(BD)$ has order two, each of these
		pairs forms a complete orbit. Thus, the six distinct
		orbits with respect to $\operatorname{Aut}(G_O(c'))$ are
		\begin{align*}
			\operatorname{Orb}_{\operatorname{Aut}(G_O(c'))}(\overline{s_{A,B}})
			&=\set{\overline{s_{A,B}},\overline{s_{C,D}}}\\
			\operatorname{Orb}_{\operatorname{Aut}(G_O(c'))}(\overline{s_{B,A}})
			&=\set{\overline{s_{B,A}},\overline{s_{D,C}}}\\
			\operatorname{Orb}_{\operatorname{Aut}(G_O(c'))}(\overline{s_{A,C}})
			&=\set{\overline{s_{A,C}},\overline{s_{C,A}}}\\
			\operatorname{Orb}_{\operatorname{Aut}(G_O(c'))}(\overline{s_{A,D}})
			&=\set{\overline{s_{A,D}},\overline{s_{C,B}}}\\
			\operatorname{Orb}_{\operatorname{Aut}(G_O(c'))}(\overline{s_{D,A}})
			&=\set{\overline{s_{D,A}},\overline{s_{B,C}}}\\
			\operatorname{Orb}_{\operatorname{Aut}(G_O(c'))}(\overline{s_{B,D}})
			&=\set{\overline{s_{B,D}},\overline{s_{D,B}}}.
		\end{align*}
		Therefore, combinatorial bisections of cardinality
		$(\{\!\{1,2\}\!\},1)$ contribute two orbits to
		$\sB/$ $\operatorname{Aut}(G_O(c))$ and six orbits to
		$\sB/\operatorname{Aut}(G_O(c'))$. Combining the contributions from all three
		cardinality types, we conclude that
		\begin{align*}
			\left|
			\sB/\operatorname{Aut}(G_O(c))
			\right|
			&=1+2+2=5\\
			\left|
			\sB/\operatorname{Aut}(G_O(c'))
			\right|
			&=2+3+6=11.
		\end{align*}
	\end{proof}

	\section{The Height Function Bisection Theorem for Convex Tetrahedra}\label{sec5}
	Within this section, we establish our primary result.
	We begin by eliminating those orbits for which the
	inherited obtuse dihedral angles, together with the
	previously established shared face obstructions,
	are sufficient to preclude height function bisections. We subsequently examine the remaining orbit representatives through an explicit analysis of the dihedral angles
	introduced by the cutting plane.
	
	\begin{lemma}\label{lemma:orbit}
		Let $ABCD$ be a convex nondegenerate tetrahedron admitting a coloring $c \in \sR$ satisfying
		\begin{equation*}
			G_O(c) \cong 2K_2 \quad \text{or} \quad G_O(c) \cong P_4.
		\end{equation*}
		Suppose $\Pi$ is an affine plane inducing a proper planar bisection $ABCD =P_0 \cup P_1$ with combinatorial bisection $\overline{s_{\Pi}}$. If the orbit of \(\overline{s_\Pi}\) under the action of \(\operatorname{Aut}(G_O(c))\) intersects the set
		\begin{equation*}
			\left\{
			\begin{aligned}
				&\overline{s_A},\ \overline{s_B},\ \overline{s_D},\\
				&\overline{s_{D,B}},\ \overline{s_{A,B}},\
				\overline{s_{C,A}},\ \overline{s_{B,A}},\\
				&\overline{s_{AB\mid CD}},\
				\overline{s_{AC\mid BD}}
			\end{aligned}
			\right\}
		\end{equation*}
		then at least one of \(P_0\) and \(P_1\) is not a height function.
	\end{lemma}
	\begin{proof}
		Without loss of generality, suppose $\overline{AD}$ and $\overline{BC}$ are obtuse in $ABCD$, and assume in addition that $\overline{BD}$ is obtuse whenever $G_O(c) \cong P_4$. First, suppose $\overline{s_{\Pi}}$ has cardinality pair $(\{\!\{1,3\}\!\},0)$. Irrespective of the orbit representative, the resulting non-tetrahedral component inherits obtuse dihedral angles from $\overline{AD}$ and $\overline{BC}$ in a manner that, by Lemma \ref{lemma:GPHC}, prevents all faces not contained in the affine plane $\Pi$ from being foundations. However, by Proposition \ref{proposition:obstructions}, the shared face contained in the affine plane $\Pi$ can never be a foundation for the non-tetrahedral component. Then, by Lemma \ref{lemma:GPHC}, the non-tetrahedral component can never be a height function.
		
		Now, suppose $\overline{s_{\Pi}}$ has cardinality pair $(\{\!\{1,2\}\!\},1)$, and consider the representatives
		\begin{equation*}
			\overline{s_{\Pi}} \in \begin{cases}
				\set{\overline{s_{D,B}}} & G_O(c) \cong 2K_2 \\
				\set{\overline{s_{D,B}},\overline{s_{A,B}},\overline{s_{C,A}},\overline{s_{B,A}}} & G_O(c) \cong P_4
			\end{cases}.
		\end{equation*}
		For each of these representatives, the boundary of every face of the resulting non-tetrahedral component that is not contained in $\Pi$ inherits an obtuse dihedral angle from $ABCD$. An application of Proposition \ref{proposition:obstructions} and Lemma \ref{lemma:GPHC} yields an argument identical to the preceding one.
		
		Finally, suppose $\overline{s_{\Pi}}$ has cardinality pair $(\{\!\{2,2\}\!\},0)$ and consider a representative \begin{equation*}
			\overline{s_{\Pi}} \in \set{\overline{s_{AB\mid CD}},\overline{s_{AC\mid BD}}}.
		\end{equation*} For each representative, both polyhedral components inherit nondegenerate segments of $\overline{AD}$ and $\overline{BC}$, and every inherited face contains at least one such segment. Thus, the only potential foundation of either component is the shared quadrilateral face. By Proposition \ref{proposition:obstructions} and Lemma \ref{lemma:GPHC}, neither component is a height function.
	\end{proof}
	\begin{theorem}\label{thm:primary}
		Let $ABCD$ be a convex nondegenerate tetrahedron admitting a coloring $c \in \sR$ satisfying $G_O(c) \cong 2K_2$ or $G_O(c) \cong P_4$. Suppose $\Pi$ is an affine plane with an associated combinatorial bisection $\overline{s_{\Pi}}$, and let $\Pi$ induce a proper planar bisection $ABCD = P_0 \cup P_1$. If $P_0$ and $P_1$ are height functions, then $P_0$ and $P_1$ must be tetrahedra.
	\end{theorem}
	\begin{proof}
		Assume $ABCD$ is a convex tetrahedron with a coloring $c \in \sR$, and let $\Pi$ be an affine plane inducing a proper planar bisection
		\begin{equation*}
			ABCD = P_0 \cup P_1
		\end{equation*}
		with associated combinatorial bisection $\overline{s_{\Pi}}$. Without loss of generality, suppose $\overline{AD}$ and $\overline{BC}$ are obtuse in $ABCD$, and assume in addition that $\overline{BD}$ is obtuse whenever $G_O(c) \cong P_4$. Let $P_0$ and $P_1$ be height functions. Assume by way of contradiction that at least one of $P_0$ and $P_1$ is not a tetrahedron. Then it follows that $\Pi$ does not induce a tetrahedral subdivision on $ABCD$, and $\overline{s_{\Pi}}$ must satisfy one of the three cardinality pairs outlined in Table \ref{tab:types}. By Proposition \ref{prop:orbits} and Lemma \ref{lemma:orbit}, it remains to analyze 
		\begin{equation*}
			\overline{s_{\Pi}} \in \begin{cases}
				\set{\overline{s_{B,C}},\overline{s_{AD\mid BC}}} & G_O(c) \cong 2K_2 \\
				\set{\overline{s_{B,C}},\overline{s_{A,D}},\overline{s_{AD\mid BC}}} & G_O(c) \cong P_4
			\end{cases}.
		\end{equation*}
		Without loss of generality, let 
		\begin{equation*}
			\operatorname{det}(B-A,C-A,D-A)>0.
		\end{equation*}
		First, let $\overline{s_{\Pi}}=\overline{s_{B,C}}$. Then $\Pi$ must intersect the 1-skeleton of $ABCD$ at two points $P$ and $Q$, each lying in the relative interior of an edge incident to a common vertex, and a vertex $V$ opposite to both $P$ and $Q$. Without loss of generality, fix $P \in \operatorname{relint}(\overline{CD})$ and $Q \in \operatorname{relint}(\overline{AC})$. Then the planar bisection on $ABCD$ by $\Pi$ is 
		\begin{equation*}
			ABCD = ABDPQ \cup BCPQ.
		\end{equation*}
		We aim to show that the dihedral angle along the edge $\overline{PQ}$ of $BPQ$ when considered in the tetrahedron $BCPQ$ is necessarily obtuse. To do so, first define the barycentric coordinate representations of $P$ and $Q$ as
		\begin{equation*}
			P = C+t(D-C), \quad Q = A+k(C-A) , \quad 0 < t,k < 1.
		\end{equation*}
		The outward normal of the face $BPQ$ with respect to $BCPQ$ is 
		\begin{equation*}
			n_{BPQ} = (P-Q) \times (Q-B).
		\end{equation*}
		Then the classification of the dihedral angle along $\overline{PQ}$ when considered in $BCPQ$ is determined by the sign of $\langle n_{BPQ},n_{ACD} \rangle$ where $n_{ACD}$ is the outward normal of the face $PCQ$. Expanding the inner product yields
		\begin{align*}
			\langle n_{BPQ},n_{ACD}\rangle
			&=\left\langle (P-Q)\times(Q-B),n_{ACD}\right\rangle\\
			&=\Big\langle
			\big[(1-k)(C-A)+t(D-C)\big]\times\big[k(C-A)-(B-A)\big],
			n_{ACD}\Big\rangle\\
			&=-(1-t)(1-k)\langle n_{ABC},n_{ACD}\rangle+t(1-k)\langle n_{ABD},n_{ACD}\rangle-tk\langle n_{BCD},n_{ACD}\rangle.
		\end{align*}
		Since $\overline{AD}$ is obtuse in $ABCD$, and $\overline{AC}$ and $\overline{CD}$ are non-obtuse in $ABCD$, we have that 
		\begin{equation*}
			\langle n_{ABC},n_{ACD} \rangle \le0, \quad \langle n_{ABD} ,n_{ACD}\rangle>0, \quad \langle n_{BCD},n_{ACD} \rangle \leq0.
		\end{equation*}
		Since $0 < t,k <1$, the first and third terms are nonnegative, and the middle term is strictly positive. Hence, $\langle n_{BPQ} ,n_{ACD}\rangle>0$. Thus, the angle along $\overline{PQ}$ when considered in $BCPQ$ is obtuse. Therefore, $BCPQ$ has obtuse edges contained within the boundary of each of its faces, and, by Lemma \ref{lemma:GPHC}, is not a height function, a contradiction. Furthermore, observe that $\overline{BD}$ does not determine the sign of the expanded product. In particular, the expression $\langle n_{ABD},n_{BCD}\rangle$ corresponding to the dihedral angle at $\overline{BD}$ does not appear in the expanded inner product. Therefore, the argument holds across both $G_O(c) \cong 2K_2$ and $G_O(c) \cong P_4$.
		
		Suppose $\overline{s_{\Pi}} = \overline{s_{A,D}}$ and let $P \in \operatorname{relint}(\overline{BD})$ and $Q \in \operatorname{relint}(\overline{CD})$. Then $\Pi$ induces the planar bisection
		\begin{equation*}
			ABCD = ADPQ \cup ABCPQ.
		\end{equation*}
		Observe that both $\overline{BP}$ and $\overline{BC}$ have obtuse dihedral angles in $ABCPQ$. Therefore, the faces $ABP$, $BCPQ$ and $ABC$ cannot be foundations of $ABCPQ$. Furthermore, Proposition \ref{proposition:obstructions} guarantees that the face $APQ$ cannot be a foundation of $ABCPQ$ either. Thus, it remains to show that the edge $\overline{AQ}$ contained in the face $ACQ$ when considered in $ABCPQ$ must necessarily be obtuse. Once more, we define the barycentric coordinate representations of $P$ and $Q$ as
		\begin{equation*}
			P = B+t(D-B), \quad Q = C+k(D-C), \quad 0 < t,k < 1.
		\end{equation*}
		The area-weighted outward (to $ABCPQ$) normal of the face $APQ$ is 
		\begin{align*}
			n_{APQ} = (A-P) \times (A-Q).
		\end{align*}
		Then the classification of the dihedral angle along the edge $\overline{AQ}$ when considered in $ABCPQ$ is determined by $\langle n_{APQ}, n_{ACD}\rangle$ where $n_{ACD}$ is the outward normal of the face $ACQ$. Expanding the inner product yields
		\begin{align*}
			\langle n_{APQ},n_{ACD}\rangle
			&=\left\langle (A-P)\times(A-Q),n_{ACD}\right\rangle\\
			&=\Big\langle
			\big[(1-t)(B-A)+t(D-A)\big]
			\times\big[(1-k)(C-A)+k(D-A)\big],
			n_{ACD}\Big\rangle\\
			&=-(1-t)(1-k)\langle n_{ABC},n_{ACD}\rangle +(1-t)k\langle n_{ABD},n_{ACD}\rangle +t(1-k)\|n_{ACD}\|^2.
		\end{align*}
		Since $\overline{AC}$ is non-obtuse and $\overline{AD}$ is obtuse in $ABCD$, it follows that
		\begin{equation*}
			\langle n_{ABC},n_{ACD} \rangle\le0, \quad \langle n_{ABD},n_{ACD} \rangle>0.
		\end{equation*}
		Once again, since $0<t,k<1$, the inner product $\langle n_{APQ} ,n_{ACD}\rangle $ is strictly positive. Therefore the edge $\overline{AQ}$ has an obtuse dihedral angle when considered in $ABCPQ$. Hence, the face $ACQ$ cannot be a foundation for $ABCPQ$. Then, by Lemma \ref{lemma:GPHC}, $ABCPQ$ is not a height function, a contradiction.
		
		\begin{remark}
			Through further reasoning, one can additionally find that the tetrahedron $ADPQ$ has an obtuse edge graph isomorphic to $P_4$, and is therefore not a height function as well.
		\end{remark}
		Finally, suppose $\overline{s_{\Pi}} = \overline{s_{AD\mid BC}}$ and let  $P \in \operatorname{relint}(\overline{BD}), Q \in \operatorname{relint}(\overline{CD}), R \in \operatorname{relint}(\overline{AB}),$ and $S \in \operatorname{relint}(\overline{AC})$. Then $\Pi$ induces the planar bisection
		\begin{equation*}
			ABCD = ADPQRS \cup BCPQRS.
		\end{equation*}
		We focus on $ADPQRS$. Since $\overline{AD}$ is obtuse in $ADPQRS$, by Lemma \ref{lemma:GPHC}, the faces $ADQS$ and $ADPR$ cannot be foundations of $ADPQRS$. Furthermore, by Proposition \ref{proposition:obstructions}, the shared quadrilateral face $PQRS$ cannot be a foundation of $ADPQRS$ either. Thus, the only potential foundations are $PQD$ and $ARS$. We show that $\overline{PQ}$ and $\overline{RS}$ necessarily have obtuse dihedral angles in $ADPQRS$. To do so, let
		\begin{align*}
			P &= B+t(D-B), \quad Q = C+ k (D-C)\\
			R &= A+u(B-A), \quad S  =  A+j(C-A)
		\end{align*}
		where $0<t,k,u,j< 1$ and $P,Q,R,S$ are coplanar. Then the outward normal of $PQRS$ with respect to $ADPQRS$ is
		\begin{align*}
			n_{PQRS} &=(P-R)\times(P-Q)\\
			&=tu(1-k)n_{BCD}\\
			&\quad +(1-t)(1-u)(1-k)n_{ABC}\\
			&\quad -k(1-t)(1-u)n_{ABD}\\
			&\quad -t(1-u)(1-k)n_{ACD}.
		\end{align*}
		The dihedral angles along the edges $\overline{PQ}$ and $\overline{RS}$ when considered in $ADPQRS$ are classified by the signs of $\langle n_{PQRS},n_{BCD}\rangle$ and $\langle n_{PQRS} ,n_{ABC}\rangle$, respectively, where $n_{BCD}$ is the outward normal to $DPQ$ and $n_{ABC}$ is the outward normal to $ARS$. Expanding the inner products gives
		\begin{align*}
			\langle n_{PQRS},n_{BCD}\rangle
			&=\left\langle (P-R)\times(P-Q),n_{BCD}\right\rangle\\
			&=tu(1-k)\|n_{BCD}\|^2\\
			&\quad +(1-t)(1-u)(1-k)
			\langle n_{ABC},n_{BCD}\rangle\\
			&\quad -k(1-t)(1-u)
			\langle n_{ABD},n_{BCD}\rangle\\
			&\quad -t(1-u)(1-k)
			\langle n_{ACD},n_{BCD}\rangle\\
		\end{align*}
		and 
		\begin{align*}
			\langle n_{PQRS},n_{ABC}\rangle
			&=\left\langle (P-R)\times(P-Q),n_{ABC}\right\rangle\\
			&=tu(1-k)
			\langle n_{BCD},n_{ABC}\rangle\\
			&\quad +(1-t)(1-u)(1-k)
			\|n_{ABC}\|^2\\
			&\quad -k(1-t)(1-u)
			\langle n_{ABD},n_{ABC}\rangle\\
			&\quad -t(1-u)(1-k)
			\langle n_{ACD},n_{ABC}\rangle.
		\end{align*}
		Since $\overline{AD}$ and $\overline{BC}$ have obtuse dihedral angles while the rest of the edges of $ABCD$ have non-obtuse dihedral angles, it follows that
		\begin{align*}
			\langle n_{ABC},n_{BCD}\rangle &>0,\\
			\langle n_{ABD},n_{BCD}\rangle,\;
			\langle n_{ACD},n_{BCD}\rangle &\le0,\\
			\langle n_{ABD},n_{ABC}\rangle,\;
			\langle n_{ACD},n_{ABC}\rangle &\le0.
		\end{align*}
		Thus, both $\langle n_{PQRS},n_{ABC} \rangle$ and $\langle n_{PQRS} ,n_{BCD}\rangle$ are strictly postive. Therefore, both $\overline{PQ}$ and $\overline{RS}$ have obtuse dihedral angles in $ADPQRS$. Consequently, neither $ARS$ nor $DPQ$ can be a foundation of $ADPQRS$, and, by Lemma \ref{lemma:GPHC}, $ADPQRS$ is not a height function, a contradiction. Since the inclusion of $\overline{BD}$ as an obtuse dihedral angle only disqualifies $DPQ$ from being a foundation and does not determine the  dihedral angle at $\overline{RS}$, the argument holds for both $G_O(c) \cong 2K_2$ and $G_O(c) \cong P_4$.
	\end{proof}
	
		\par\medskip
	\noindent\textbf{Correspondence}
	\medskip
	
	\noindent Connor Castillo,
	\href{mailto:connorjcastillo@gmail.com}{\nolinkurl{connorjcastillo@gmail.com}}.
	\par

\end{document}